\documentclass[11pt,a4paper]{article}
\usepackage[margin=24mm]{geometry}
\usepackage[T1]{fontenc}
\usepackage{lmodern}
\usepackage{amsmath,amssymb,amsthm,booktabs,needspace}
\usepackage[hidelinks]{hyperref}
\hypersetup{pdftitle={The sharp threshold for the Tur\'an number of friendship graphs},
            pdfauthor={Ailian Chen and Jiahuang Lin},
            pdfsubject={Extremal graph theory}}

\newcommand{\ex}{\operatorname{ex}}
\newcommand{\dotcup}{\mathbin{\dot\cup}}
\newtheorem{theorem}{Theorem}
\newtheorem{lemma}[theorem]{Lemma}
\newtheorem{proposition}{Proposition}
\allowdisplaybreaks[2]
\title{The sharp threshold for the Tur\'an number of friendship graphs}
\author{Ailian Chen and Jiahuang Lin\\[0.4em]
  \small School of Mathematics and Statistics, Fuzhou University\\
  \small Fuzhou, Fujian Province 350108, China\\[0.25em]
  \small Corresponding author: Ailian Chen
  (\href{mailto:elian1425@fzu.edu.cn}{\texttt{elian1425@fzu.edu.cn}})\\
  \small Jiahuang Lin: \href{mailto:2182889071@qq.com}{\texttt{2182889071@qq.com}}}
\date{}
\makeatletter
\renewcommand{\@maketitle}{%
  \newpage
  \begin{center}
    {\LARGE\@title\par}
    \ifx\@author\@empty\else
      \vskip 1em
      {\large \begin{tabular}[t]{c}\@author\end{tabular}\par}
    \fi
    \ifx\@date\@empty\else
      \vskip .5em
      {\small\@date\par}
    \fi
  \end{center}
}
\makeatother

\begin{document}
\maketitle

\begin{abstract}
Let $F_r$ consist of $r$ triangles sharing a vertex and otherwise vertex-disjoint. Erd\H{o}s, F\"uredi, Gould and Gunderson proved
that $\ex(n,F_r)=\lfloor n^2/4\rfloor+f_r$ for $n\ge50r^2$, where
$f_r=r^2-r$ for odd $r$ and $f_r=r^2-3r/2$ for even $r$.
We prove their conjecture that the formula holds for $n\ge4r$.
The sharp threshold $n_*(r)$ is $4r-1$ for odd $r\ge3$ and $4r-3$
for even $r\ge2$. For $r\ge3$, the formula overestimates the
Tur\'an number at order $n_*(r)-1$ by exactly one. We characterize
all extremal graphs for $n\ge n_*(r)$. The key step uses two
Tutte--Berge barriers to select vertices to move from one part of
a partition to the other.
\end{abstract}



\section{Introduction}

Let $F_r=K_1\vee rK_2$ be the friendship graph. Its Tur\'an number
$\ex(n,F_r)$ is the maximum number of edges in an $n$-vertex
$F_r$-free graph. For $n\ge0$, set $T(n)=\lfloor n^2/4\rfloor$ and
\[
 U_r(n)=T(n)+f_r,\qquad
 f_r=\begin{cases}
 r^2-r,&r\text{ odd},\\
 r^2-3r/2,&r\text{ even}.
 \end{cases}
\]
Erd\H{o}s, F\"uredi, Gould and Gunderson~\cite[Theorem 2.1]{EFGG}
proved $\ex(n,F_r)=U_r(n)$ for $n\ge50r^2$ and conjectured it for
$n\ge4r$ (see~\cite[p.~90]{EFGG} and the discussions in~\cite{LNSZ,LFP}).
Their constructions attain $U_r(n)$ for odd $r\ge3$ and $n\ge4r-1$,
and for even $r$ and $n\ge4r-3$. Mantel's theorem~\cite{Mantel}
settles $r=1$; for $r=2$, the formula holds for $n\ge5$~\cite[Theorem~3.2]{EFGG}.

For $n\ge50r^2$, the extremal family, as formulated in~\cite[Lemma~12]{LLL},
consists of balanced complete bipartite graphs with an $f_r$-edge graph
of maximum degree and matching number at most $r-1$ added within
one part. The restriction in~\cite[p.~90]{EFGG} to $2r-1$ vertices
when $r$ is even need not hold for all additions. Up to isolated
vertices, the additions were classified by Balachandran and Khare~\cite{BK}
for odd $r\ge3$ and by Liu, Lu and Luo~\cite[Lemma~14]{LLL}
for even $r\ge4$.

For $K_1$, we allow a bipartition with an empty part.

\begin{theorem}\label{thm:main}
Put $n_*(1)=1$ and, for $r\ge2$, define
\[
 n_*(r)=
 \begin{cases}
 4r-1,&r\text{ odd},\\
 4r-3,&r\text{ even}.
 \end{cases}
\]
For every $r\ge1$, the least positive integer $N$ such that
$\ex(n,F_r)=U_r(n)$ for all $n\ge N$ is $n_*(r)$.
Furthermore, $\ex(4,F_2)=6$, and for $r\ge3$,
\[
 \ex(n_*(r)-1,F_r)=U_r(n_*(r)-1)-1 .
\]

For $n\ge n_*(r)$, start with a balanced complete bipartite graph
on $n$ vertices and add the edges of a graph $J$ with
$\Delta(J),\nu(J)\le r-1$ and $e(J)=f_r$ within one part.
Every graph so obtained is extremal. The only extremal graph
outside this family is $K_4$ with a pendant vertex when $(r,n)=(2,5)$.
\end{theorem}

At order $n_*(r)-1$, two extremal constructions can have different
part sizes. For example, $\ex(12,F_4)=45$. One construction adds
$K_{3,3}$ to a part of $K_{6,6}$. Another subdivides one edge of
$K_{3,3}$ and embeds the resulting graph in the larger part of $K_{7,5}$.
Both graphs are $F_4$-free by Section~\ref{sec:prelim}, since each
added graph has maximum degree and matching number at most three.
The edge counts are $36+9=35+10=45$, but the degree sequences are
$(9^6,6^6)$ and $(8^6,7^6)$, respectively, with exponents denoting
multiplicities.

For fixed $0<\alpha\le1/4$ and $r=\lfloor\alpha n\rfloor$,
Theorem~\ref{thm:main} gives $\ex(n,F_r)=(1/4+\alpha^2)n^2+O(n)$
as $n\to\infty$. This answers the first part of a question of
DeBiasio and Wimbish~\cite[Problem~1.5]{DW}. The related
minimum-degree problem has been studied via star--fan Ramsey
numbers~\cite{ZBC,DW}.

The edge problem extends to intersecting cliques~\cite{CGPW} and
suspensions of edge-critical graphs~\cite{HLZ}. For friendship
graphs, the corresponding spectral problem asks for the largest
adjacency spectral radius of an $F_r$-free graph of given
order~\cite{CFTZ,LFP,ZLX}. For the bowtie, the sharp threshold
for the spectral characterization is $n=7$~\cite[Theorem~1.7]{LLP}.

\paragraph{Proof strategy.}
For $F_r$-free graphs with $r\ge3$, $n\ge24r^2$,
$\delta(G)>n/2-r$ and $\Delta(G)>n/2$,
Erd\H{o}s et al.\ obtain a partition whose parts have matching
numbers at most $r-1$ and satisfy $d_X(v)+\nu(G[N_Y(v)])\le r-1$
for $v\in X$ and both orderings $(X,Y)$~\cite[Lemma~5.1]{EFGG}.
Lemma~\ref{lem:partition} extends their counting argument
\cite[Lemma~6.2]{EFGG} by dropping the matching-number restrictions:
the loss from imbalance gives the total edge bound and its equality case.

For $r\ge5$, Sections~\ref{sec:initial} and~\ref{sec:induction}
establish the bound and equality structure by induction, using the
independence-number bound of Section~\ref{sec:independence}.
A barrier in the neighborhood of a maximum-degree vertex defines
$A,B$; a second barrier in $G[A]$ supplies a complementary
degree-deficit estimate. If $\nu(G[A])=r-1+k\ge r$, comparing the estimates
allows us to transfer $k$ vertices from $A$ to $B$ and apply
Lemma~\ref{lem:joint}.
Section~\ref{sec:small} handles $r\le4$.

\section{Preliminaries and extremal constructions}\label{sec:prelim}

All graphs are finite and simple. Write $N(v)$ and $d_G(v)$ for the
neighborhood and degree of $v$ in $G$. For $X\subseteq V(G)$, put
$N_X(v)=N(v)\cap X$, $d_X(v)=|N_X(v)|$, and $e_X=e(G[X])$.
For disjoint vertex sets $X,Y$, let $e(X,Y)$ be the number of edges
with one end in each set.
We write $\nu(G),\delta(G),\Delta(G),\alpha(G)$ for the matching number,
minimum degree, maximum degree, and independence number, respectively.
Put $x_+=\max\{x,0\}$. For a graph of order $n$, let $\varepsilon=n\bmod2$.

\emph{Matching estimates.}
A graph $G$ is $F_r$-free if and only if $\nu(G[N(v)])\le r-1$ for
every $v\in V(G)$. Let $X,Y$ be disjoint vertex sets in an $F_r$-free
graph. If every pair of distinct vertices in $X$ has at least $r$
common neighbors in $Y$, then $\Delta(G[X])\le r-1$. Indeed, if $v\in X$ had
$r$ neighbors in $X$, we could match each of them to a distinct
vertex of $N_Y(v)$, obtaining a matching of size $r$ in $G[N(v)]$.

Restricting a matching to a smaller vertex set loses at most one
edge per deleted vertex. We also use the following observation:
two vertices left unmatched by a maximum matching of size $q$
have degree sum at most $2q$. Neither has an unmatched neighbor,
and three edges from the two vertices to the ends of a single matched
edge would yield an augmenting path of length three.

For nonnegative integers $p,q$, let $f(p,q)$ be the maximum number
of edges in a graph with matching number at most $p$ and maximum
degree at most $q$. By Chv\'atal and Hanson~\cite{CH},
\begin{equation}\label{eq:ch}
 f(p,q)=pq+\lfloor q/2\rfloor\left\lfloor
          \frac{p}{\lceil q/2\rceil}\right\rfloor\quad(q\ge1),
 \qquad f(p,0)=0.
\end{equation}
The diagonal case $f(r-1,r-1)=f_r$ is due to Abbott, Hanson and
Sauer~\cite{AHS}. For $r\ge3$, write $f_r=(r-1)^2+\theta$, where
$\theta=r-1$ for odd $r$ and $\theta=(r-2)/2$ for even $r$.
Increasing $p$ by one increases $f(p,r-1)$ by at most
$r-1+\lfloor (r-1)/2\rfloor$, so
$f(r-1+k,r-1)<f_r+2(r-1)k$ for $r\ge2$ and $k\ge1$.

For a component $C$, let $w(C)=\lfloor |V(C)|/2\rfloor$.
The Tutte--Berge formula~\cite{LP} states that
\begin{equation}\label{eq:tb}
 \nu(G)=\min_{X\subseteq V(G)}
 \left\{|X|+\sum_{C\text{ component of }G-X}w(C)\right\}.
\end{equation}
A set $X$ attaining this minimum is a \emph{barrier} of $G$.

\emph{Degree estimates.}
In a graph $H$, deleting an edge incident with a vertex of degree
greater than an integer $j\ge0$ decreases
$\sum_{v\in V(H)}(d_H(v)-j)_+$ by at least one.
The initial sum thus bounds the number of deletions needed to obtain
a spanning subgraph $H'$ with $\Delta(H')\le j$ and $\nu(H')\le\nu(H)$.
Hence $e(H')\le f(\nu(H),j)$ by~\eqref{eq:ch}, giving
\begin{equation}\label{eq:reduction}
 e(H)\le f(\nu(H),j)+\sum_{v\in V(H)}(d_H(v)-j)_+ .
\end{equation}
For a component $C$ and $x\ge0$, we also have
\begin{equation}\label{eq:clip}
 \sum_{v\in V(C)}\min\{d_C(v),x\}
 \le (2w(C)+1)\min\{2w(C),x\}
 \le 2w(C)(x+1).
\end{equation}
The last inequality follows by separating $x\le2w(C)$ from
$x\ge2w(C)$. For a nontrivial component equality throughout
holds exactly when $x=2w(C)$ and $C\cong K_{2w(C)+1}$.
For an isolated vertex both inequalities are equalities for all $x$.

We use the upper-bound form of the degree estimate in
\cite[Lemma~6.1]{EFGG}. Here $r-1$ is an upper bound on $\Delta(H)$, not necessarily its exact value.
For $\Delta(H)\le r-1$ and $0\le j\le r-3$,
\begin{equation}\label{eq:truncation}
 \sum_{v\in V(H)}\min\{d_H(v),j\}\le(r-1+j)\nu(H).
\end{equation}
Indeed, for a barrier $W$ of $H$, each component $C$ of $H-W$
contributes at most $2w(C)(j+1)\le(r-1+j)w(C)$ by~\eqref{eq:clip}.
Restoring $W$ adds at most $j|W|$ from its vertices and at most
$(r-1)|W|$ from its edges to $V(H)\setminus W$. Now apply~\eqref{eq:tb}.

For $1\le j\le r-3$, equality in~\eqref{eq:truncation} is attained by
$H=K_{1,r-1}$. For $r\ge4$, the integer range $j\le r-3$ is sharp:
at $j=r-2$, take $H=K_r$ for odd $r$, and $H=K_{r-1}$ for even $r$.
The left-hand side exceeds the right-hand side by $(r-3)/2$ and
$(r-2)/2$, respectively, both positive.

\emph{Extremal constructions.}
Adding the edges of a graph $J$ with $\Delta(J),\nu(J)\le r-1$ within
one part of a complete bipartite graph gives an $F_r$-free graph.
If $v$ lies in the opposite part, then $G[N(v)]$ consists of $J$ and
possibly some isolated vertices. If $v$ lies in the part containing
$J$, its neighbors within that part form a vertex cover of $G[N(v)]$.
We call this the \emph{balanced construction} when the bipartite graph is
balanced and $e(J)=f_r$.

For odd $r\ge3$, take $J=K_r\dotcup K_r$. Then
$\Delta(J)=\nu(J)=r-1$ and $e(J)=r(r-1)=f_r$.
For even $r\ge4$, arrange $2r-1$ vertices in cyclic order and join
each pair at cyclic distance at most $(r-2)/2$. The pairs at distance
$r-1$ form a spanning cycle since $\gcd(r-1,2r-1)=1$. Add a matching of
size $r-1$ from that cycle. The resulting graph has one vertex of
degree $r-2$ and all other vertices of degree $r-1$, so $e(J)=f_r$.
It has $2r-1$ vertices, hence $\nu(J)\le r-1$.

For $r\ge3$, the constructions above attain the minimum order
$s=\lceil2f_r/(r-1)\rceil$ allowed by $2e(J)\le (r-1)|V(J)|$.
A balanced complete bipartite graph has a part of size at least $s$
exactly when $n\ge2s-1=n_*(r)$. Adding $J$ to the larger part
of $K_{s,s-2}$ gives $s(s-2)+f_r=U_r(2s-2)-1$ edges.
For even $r\ge4$, we have $s=2r-1$ and $(r-1)s-2f_r=1$. Thus the admissible additions on $s$ vertices are
exactly the graphs with one vertex of degree $r-2$ and all other
degrees $r-1$, since their order already gives $\nu(J)\le r-1$.

To classify the possible additions, we record the equality
conditions in the component edge bounds from~\eqref{eq:tb}. Let $J$ be any graph with $\Delta(J),\nu(J)\le r-1$ and $e(J)=f_r$.
For $r=1,2$, it has zero or one edge, respectively. For $r\ge3$,
take a barrier $W$ of $J$.
At most $(r-1)|W|$ edges meet $W$, with equality exactly when $W$ is
independent and its vertices have degree $r-1$. A component $C$
of $J-W$ has at most $(r-1)w(C)$ edges if its order is even or at most
$r-1$, by the degree-sum bound in the even case and the complete-graph
bound for odd order at most $r-1$. An odd component of order greater
than $r-1$ has at most
$(r-1)w(C)+\lfloor (r-1)/2\rfloor$ edges. Since
$|W|+\sum_Cw(C)=\nu(J)\le r-1$, only these large odd components can
contribute to the excess of $e(J)$ over $(r-1)^2$.

For odd $r$, the edge count $f_r=r(r-1)$ requires two odd components
of order greater than $r-1$. Each contributes at least $(r-1)/2$ to the
sum in~\eqref{eq:tb}, so $W=\varnothing$ and both components have
order $r$. Equality forces both to be complete, giving $2K_r$
together with any isolated vertices.

For even $r\ge4$, the extra $(r-2)/2$ edges require an odd component $C$
of order greater than $r-1$. As $w(C)\ge r/2$, every other
component has order at most $r-1$. Equality gives $\nu(J)=r-1$ and
forces $C$ to have one vertex of degree $r-2$ in $C$ and all others
of degree $r-1$. Each other component $C'$ has $(r-1)w(C')$ edges and
order at most $r-1$, so the complete-graph bound forces it to be $K_1$
or $K_{r-1}$. If a component is $K_{r-1}$, then
$w(C)+w(K_{r-1})\ge r-1$, so $W=\varnothing$ and $C$ has order $r+1$.
In this case the nontrivial components of $J$ are $K_{r-1}$ and $C$.
Such a $C$ is obtained from $K_{r+1}$ by deleting the edges of a
three-vertex path and of a perfect matching on the remaining vertices.

Otherwise $J-W$ consists of $C$ and isolated vertices forming a
set $I$. We have $|V(C)|=2(r-1-|W|)+1$ and
$|W|\le(r-2)/2$. The sets $W$ and $I$ are independent. Every
vertex of $W$ has degree $r-1$ in $J$, and there are no edges from
$I$ to $C$. Any edge from $W$ to $C$ meets the vertex of degree
$r-2$ in $C$, so there is at most one such edge. Conversely, both
forms satisfy $\Delta(J)\le r-1$ and $e(J)=f_r$ by the stated degree
conditions (each vertex of $I$ has degree at most $|W|$ in the second
form). For the matching bound in~\eqref{eq:tb}, take the empty set
in the first form and $W$ in the second.

\subsection{A partition from a maximum-degree vertex}\label{sec:decomp}

Let $G$ be an $n$-vertex $F_r$-free graph. Choose a vertex $v_0$
of degree $\Delta=\Delta(G)$ and a barrier $W$ of $G[N(v_0)]$.
Set $B=N(v_0)\setminus W$, $A=V(G)\setminus B$, $J=G[A]$.
For $v\in A$ let $m_v=|B\setminus N(v)|$, and for $v\in B$ let
$m_v=|A\setminus N(v)|$.
\begin{center}
\begin{tabular}{@{}ll@{}}
\toprule
Quantity & Meaning\\
\midrule
$h=|W|,\ q=r-1-h$ & Barrier size and bound on $\sum_C w(C)$ in $G[B]$\\
$a=|A|,\ b=|B|,\ p=\nu(J)$ & Part orders and matching number in $A$\\
$m_v,\ M=ab-e(A,B)$ & Missing cross edges at $v$ and in total\\
$K=T(n)-ab$ & Loss from imbalance\\
$S=e(G)-T(n)$ & Edge surplus over $T(n)$\\
\bottomrule
\end{tabular}
\end{center}
Thus $\Delta=b+h$, $M=\sum_{v\in A}m_v=\sum_{y\in B}m_y$,
$K=\lfloor(a-b)^2/4\rfloor$ and $S=e_A+e_B-M-K$.

\emph{Bounds from the matching number in $A$.}
For $y\in B$, restricting a maximum matching of $J$ to $N_A(y)$
removes at most $m_y$ edges. Matchings in $G[N_A(y)]$ and
$G[N_B(y)]$ together form a matching in $G[N(y)]$. Thus
\[
 \nu(G[N_A(y)])\ge p-m_y,\qquad
 m_y\ge p-r+1+\nu(G[N_B(y)]) .
\]
In particular $M\ge b(p-r+1)_+$.

\emph{Bounds from the barrier $W$.}
Since $W$ is a barrier of $G[N(v_0)]$ and $\nu(G[N(v_0)])\le r-1$,
we have $h+\sum_C w(C)\le r-1$,
where $C$ ranges over the components of $G[B]$.
A component $C$ has at most $2w(C)+1$ vertices and
$w(C)(2w(C)+1)$ edges. Hence
\begin{equation}\label{eq:cap}
 \sum_{C\text{ component of }G[B]}w(C)\le q,\qquad
 e_B\le q(2q+1),\qquad \Delta(G[B])\le2q .
\end{equation}
At most $3q$ vertices of $G[B]$ are nonisolated, since
$|V(C)|\le3w(C)$ for each nontrivial component.

\emph{Edge and degree-deficit bounds.}
For $v\in A$, $d_G(v)\le b+h$ gives $d_A(v)\le h+m_v$.
Thus $2e_A\le ah+M$ and $\sum_{v\in A}(d_A(v)-h)_+\le M$.
By~\eqref{eq:reduction}, $e_A-M\le f(p,h)$.
Hence
\begin{equation}\label{eq:edgecaps}
 S\le \min\{(ah-M)/2,\ f(p,h)\}+e_B-K .
\end{equation}
For $\Delta\ge a$, a vertex $y\in B$ satisfies
$\Delta-d_G(y)\ge\Delta-a-\min\{d_B(y),\Delta-a\}$.
Summing over $B$ and applying~\eqref{eq:clip} to its components gives
\begin{equation}\label{eq:deficiency}
 \begin{aligned}
 n\Delta-2e(G)&\ge\sum_{y\in B}(\Delta-d_G(y))\\
 &\ge b(\Delta-a)-2q(\Delta-a+1)\\
 &=(b-2q)(\Delta-a)-2q .
 \end{aligned}
\end{equation}

\emph{Small positive $q$.}
Let $r\ge5$ and $1\le q<(r-2)/2$. Then
$f(r-1,h)+q(2q+1)\le f_r$, with equality exactly at $(r,q)=(6,1)$.
For odd $r$, the bound $f(r-1,h)\le (r-1)h+r-1$ gives
$f_r-f(r-1,h)-q(2q+1)\ge q(r-2q-2)>0$. For even $r$ and $q=1$,
\eqref{eq:ch} gives the difference $(r-6)/2$. For even $r$ and
$2\le q\le(r-4)/2$, the bound $f(r-1,h)\le (r-1)h+r-1$ gives the lower bound
\[
 q(r-2-2q)-r/2
 = (r-8)/2+(q-1)(r-4-2q)\ge(r-8)/2 .
\]
At
$r=8$ and $q=2$, the exact difference is $52-39-10=3$.

If $p\le r-1$ and $S\ge f_r$ in this range, \eqref{eq:edgecaps}
forces $(r,q)=(6,1)$, $K=0$, $e_B=3$, and $e_A-M=24>f(4,4)$.
Thus $p=5$ and $G[B]$ consists of a triangle and isolated vertices.
Since $48+M\le4a$, we have $a\ge12$ and $M=0$ if $a=12$.
If $a\ge13$ and $\delta(G)\ge a$, then $m_y\le d_B(y)$ for
$y\in B$, so $M\le6$. Since $b\ge a-1\ge12$, any two vertices in
$A$ have at least six common neighbors in $B$. Thus $\Delta(J)\le5$,
which gives $e_A\le27$ and $M\le3$.

Thus if $a=12$ or $\delta(G)\ge a$, then $M\le3$.
Some vertex $y$ of the triangle therefore has $m_y\le1$.
As $p=5$, $G[N_A(y)]$ has a matching of size four. Each other
triangle vertex shares at least $a-M\ge10$ neighbors with $y$ in
$A$. We can match the two other triangle vertices to distinct
common neighbors outside the eight endpoints. This gives six
disjoint edges in $G[N(y)]$, a contradiction.
The only remaining possibility is
\begin{equation}\label{eq:triangle}
 r=6,\qquad q=1,\qquad K=0,\qquad a\ge13,\qquad \delta(G)<a.
\end{equation}

\subsection{Local matchings and vertex transfer}

The following local matching estimate applies to disjoint sets
that need not partition $V(G)$.

\begin{lemma}[Local matching]\label{lem:local}
Let $r\ge1$ and let $A,B$ be disjoint vertex sets in an $F_r$-free graph,
$y\in B$, and $c=d_B(y)\le r-1$. Suppose the neighbors of $y$ in $B$
can be ordered as $w_1,\ldots,w_c$ so that
\[
 |N_A(y)\cap N_A(w_i)|\ge 2(r-c)+i\qquad(1\le i\le c).
\]
Then, writing $p=\nu(G[A])$ and $m_y=|A\setminus N(y)|$, we have
\begin{equation}\label{eq:localB}
 d_B(y)+\nu(G[N_A(y)])\le r-1,\qquad m_y\ge p-r+1+d_B(y).
\end{equation}
In particular, the uniform lower bound $2r-c$ suffices.
\end{lemma}
\begin{proof}
For $c=0$ the first inequality follows from $F_r$-freeness.
Otherwise, if it fails, choose $r-c$ disjoint edges in
$G[N_A(y)]$. At step $i$, their endpoints and the $i-1$ partners
already chosen exclude at most $2(r-c)+i-1$ vertices of $A$.
We can therefore match $w_i$ to a new common neighbor. This yields
$r$ disjoint edges in $G[N(y)]$, a contradiction. Restricting a
maximum matching of $G[A]$ to $N_A(y)$ loses at most $m_y$ edges,
giving the second inequality.
\end{proof}

The uniform bound is sharp for every $1\le c\le r-1$.
Partition $K_{2r}$ into $A,B$ with $|B|=c+1$ and fix $y\in B$.
This graph has too few vertices to contain $F_r$. Each neighbor
of $y$ in $B$ shares exactly $2r-1-c$ neighbors with $y$ in $A$, yet
\[
 c+\nu(G[N_A(y)])=c+\lfloor(2r-1-c)/2\rfloor
 =r-1+\lceil c/2\rceil>r-1 .
\]
This example satisfies all the ordered bounds except the last,
which it misses by one.

In the next estimate we divide the number of missing edges between
$B$ and $R=A\setminus Z$ equally between the two internal edge counts.

\begin{lemma}[Counting on both sides of a partition]\label{lem:split}
Let $r\ge2$ and let $G$ be an $n$-vertex graph with a partition
$A,B$. Suppose $0\le h\le r-1$, $\Delta(G)\le |B|+h$, and
$\sum_C w(C)\le q=r-1-h$, where the sum is over the components of
$G[B]$. Let $p=\nu(G[A])$ and take a barrier $Z$ of $G[A]$ with
$0\le t=p-|Z|\le r-1$. If every $y\in B$ has at least $p-r+1+d_B(y)$
nonneighbors in $A$, then with $S=e(G)-T(n)$ and
$K=T(n)-|A||B|$,
\begin{equation}\label{eq:split}
 S\le ph+qr-(q-1)t-K.
\end{equation}
\end{lemma}
\begin{proof}
Let $R=A\setminus Z$ and let $M_R$ count missing edges between
$B$ and $R$. Each $y\in B$ has at most $|Z|$ nonneighbors in $Z$, so
$d_B(y)-|R\setminus N(y)|\le r-1-t$. For $v\in R$, the maximum-degree
bound gives $d_R(v)-|B\setminus N(v)|\le h$. Each difference is
also at most the corresponding internal degree. Applying
\eqref{eq:clip} in each component, and using the bounds on
$\sum_Cw(C)$ in $G[B]$ and $G[R]$, gives
\[
 e_B-M_R/2\le q(r-t),\qquad e_R-M_R/2\le t(h+1).
\]
Counting edges incident with $Z$ gives
\[
 S=e_B+e_R-M_R-K+\sum_{v\in Z}(d_G(v)-|B|)-e_Z.
\]
Since $|Z|=p-t$ and $d_G(v)-|B|\le h$, we obtain
\[
 S\le q(r-t)+t(h+1)+(p-t)h-K
   =ph+qr-(q-1)t-K.
\]
\end{proof}

Suppose we move $Y$ from the side containing $R$ to the side
containing $B$. The next lemma bounds the edges incident with $Y$
in terms of the missing edges between $B$ and $R$.

\begin{lemma}[Vertex transfer]\label{lem:joint}
Let $r\ge2$ and let $B,R,Y$ be disjoint sets in an $F_r$-free graph, with
$|R|=s\ge r-1+k$, $|Y|=k$ and $1\le k\le r-1$. Put
$M_R=|B|s-e(B,R)$. If $d_R(v)>r-1+M_R/(r-1)$ for every $v\in Y$, then
\[
 2e_Y+e(Y,B)+e(Y,R)\le k(r-1+s)+M_R .
\]
In particular, after placing $Y$ on the side containing $B$,
\[
 e(G[B\cup R\cup Y])\le e_B+e_R+(|B|+k)s+k(r-1)-e_Y .
\]
The two bounds have the same equality cases. Equality holds if and only if $M_R=0$ and
\[
 d_R(v)=s,\qquad d_B(v)+d_Y(v)=r-1\qquad(v\in Y).
\]
\end{lemma}
\begin{proof}
Fix $v\in Y$. The bipartite graph between $N_R(v)$ and
$N_B(v)\cup N_Y(v)$ lies in $G[N(v)]$, hence has matching
number at most $r-1$. By K\H{o}nig's theorem it has a vertex cover
of size at most $r-1$. Let $U$ be the vertices
of this bipartite graph outside the cover and put $i=|U\cap R|$.
Then $i\ge d_R(v)-r+1>M_R/(r-1)$ and
\[
 i|U\cap B|\le M_R,\qquad |U\cap B|<r-1 .
\]
There are no edges between uncovered vertices in opposite parts.
We claim that $|U|\le s+M_R/k$, with equality only if $U=R$ and $M_R=0$.
If $i<k$, then $|U\cap Y|\le k-1$ and
\[
 \begin{aligned}
 |U|-M_R/k&\le i+(1-i/k)|U\cap B|+k-1\\
           &\le i+(r-1)(1-i/k)+k-1\le r+k-2<s.
 \end{aligned}
\]
If $i\ge k$, then $|U\cap B|\le M_R/i\le M_R/k$.
When $U\cap Y\ne\varnothing$, any $w\in U\cap Y$ misses all
vertices of $U\cap R$. Thus $i\le s-d_R(w)<s-r+1$, so
$|U\cap(R\cup Y)|\le i+k-1<s$.
Otherwise $|U\cap(R\cup Y)|=i\le s$. Equality in the bound on
$|U|$ now requires $i=s>k$ and $|U\cap B|=M_R/k$, which by
$|U\cap B|\le M_R/i$ forces $M_R=0$ and $U=R$.

Consequently
\[
 d_R(v)+d_B(v)+d_Y(v)\le r-1+|U|\le r-1+s+M_R/k .
\]
Summing over $Y$ proves the first bound. Equality requires $U=R$
and a cover of size $r-1$ at every $v\in Y$, hence $M_R=0$,
$d_R(v)=s$ and $d_B(v)+d_Y(v)=r-1$ throughout $Y$.
Conversely, these conditions give equality. Adding
$e_B+e_R+|B|s-M_R-e_Y$ to both sides gives the equivalent second bound.
\end{proof}

For any $1\le k\le r-1$ and $s\ge r-1+k$, equality is attained by
$K_r\vee\overline{K_s}$, with independent set $R$, any $k$ clique
vertices in $Y$, and the rest in $B$. It is $F_r$-free: the $r-1$ clique
neighbors of a clique vertex cover all edges of its neighborhood,
and a vertex in $R$ has neighborhood $K_r$. Here $M_R=0$,
$d_R(v)=s$ and $d_B(v)+d_Y(v)=r-1$ for every $v\in Y$.

The strict degree condition is necessary. Take $Y=\{y\}$,
$|R|=r$, $|B|=r+1$, all edges between $R\cup Y$ and $B$, and
exactly $r-1$ edges from $y$ to $R$, with no other edges. This is
the $F_r$-free construction with a star $K_{1,r-1}$ in one part.
Here $M_R=0$ and $d_R(y)=r-1$, but $y$ has $2r>r+s-1=2r-1$
neighbors in $R\cup B$.

\subsection{Local conditions and extension of extremal graphs}

\begin{lemma}\label{lem:partition}
Let $r\ge3$. Suppose an $n$-vertex graph $G$ has a partition into
nonempty sets $X,Y$ satisfying
\[
 d_X(v)+\nu(G[N_Y(v)])\le r-1\quad(v\in X),\qquad
 d_Y(v)+\nu(G[N_X(v)])\le r-1\quad(v\in Y).
\]
Then $e(G)\le U_r(n)$. At equality, $G$ has the balanced construction
with parts $X,Y$.
\end{lemma}
\begin{proof}
We extend the counting argument of~\cite[Lemma~6.2]{EFGG}, assuming
only the local inequalities~\cite[(6)]{EFGG}.
Write $a=|X|$, $b=|Y|$,
$M=ab-e(X,Y)$, $p_X=\nu(G[X])$, and $p_Y=\nu(G[Y])$.
Both induced subgraphs have maximum degree at most $r-1$. Write $m_v$
for the number of nonneighbors of $v$ in the opposite part.
Restricting a maximum matching in that part to $N(v)$ removes at
most $m_v$ edges. Thus
\[
 d_X(v)-m_v\le r-1-p_Y\quad(v\in X),\qquad
 d_Y(v)-m_v\le r-1-p_X\quad(v\in Y).
\]
\emph{A part with matching number at least $r$.}
If $p_X=r-1+k\ge r$, summing over $Y$ gives $M\ge bk+2e_Y$, whereas
$e_X\le f(r-1+k,r-1)<f_r+2(r-1)k$. The loss due to imbalance satisfies
$T(n)-ab=\lfloor(a-b)^2/4\rfloor\ge(2r-2-b)k$.
For $b\ge2r-2$ the right side is nonpositive. For $b<2r-2$,
$a\ge2r+2k-2$ gives $(a-b)^2/4\ge(2r-2-b+2k)^2/4\ge(2r-2-b)k$;
the last quantity is an integer. It follows that
\[
 e(G)\le ab+e_X-bk-e_Y
 <ab+f_r+(2r-2-b)k\le U_r(n).
\]
Interchanging $X$ and $Y$ gives the same strict bound when $p_Y\ge r$.
\emph{Both matching numbers at most $r-1$.}
We may now assume $p_X,p_Y\le r-1$. If $p_X=r-1$ and
$p_Y>0$, then $M\ge2e_Y$ and $e_X+e_Y-M\le f_r-e_Y<f_r$.
The same argument applies when $p_Y=r-1$ and $p_X>0$.

Suppose $1\le p_X,p_Y<r-1$. If either matching number is one, the
disjoint union of $G[X]$ and $G[Y]$ has matching number at most $r-1$,
so $e_X+e_Y\le f_r$. Equality in $e_X+e_Y-M\le f_r$ requires $M=0$.
The local conditions then bound the maximum degree in each part by
$r-2$, giving $e_X+e_Y\le f(r-1,r-2)\le (r-1)^2<f_r$.

Now suppose $2\le p_X,p_Y\le r-2$. Apply~\eqref{eq:truncation}
to $G[X]$ with $j=r-1-p_Y$ and to $G[Y]$ with $j=r-1-p_X$.
At each vertex the excess over the truncation level
is at most $m_v$. Consequently,
\[
 \begin{aligned}
 2e_X-M&\le p_X(2r-2-p_Y),\\
 2e_Y-M&\le p_Y(2r-2-p_X).
 \end{aligned}
\]
Adding and dividing by two gives
\[
 e_X+e_Y-M\le (r-1)^2-(r-1-p_X)(r-1-p_Y)<f_r .
\]

\emph{Equality.}
It remains to consider an independent part. The other has at most $f_r$ edges
by~\eqref{eq:ch}. Since $e(G)=ab+e_X+e_Y-M$ and $ab\le T(n)$,
equality requires $ab=T(n)$, $M=0$, and $f_r$ edges in that part.
\end{proof}

\begin{lemma}\label{lem:extension}
Let $r\ge2$ and let $G$ be $F_r$-free. Suppose that $X,Y\subseteq V(G)$
are disjoint, $|Y|\ge r$, and every vertex of $X$ is adjacent to
every vertex of $Y$. If $J=G[X]$ has $\Delta(J),\nu(J)\le r-1$ and
$e(J)=f_r$, then no vertex outside $X\cup Y$ has neighbors in both
$X$ and $Y$.
\end{lemma}
\begin{proof}
Suppose $u\notin X\cup Y$ is adjacent to $v\in X$ and $y\in Y$.
A matching of size $r-1$ in $J-v$ would combine with $uv$ to give a
matching of size $r$ in $G[N(y)]$. Thus $\nu(J-v)\le r-2$,
and~\eqref{eq:ch} gives
$d_J(v)=f_r-e(J-v)\ge f_r-f(r-2,r-1)\ge r-1$.
Match $r-1$ neighbors of $v$ in $J$ to distinct vertices of
$Y\setminus\{y\}$, which has at least $r-1$ vertices. Together
with $uy$, these edges form a matching of size $r$ in $G[N(v)]$.
\end{proof}

In an $n$-vertex $F_r$-free graph with $r\ge2$ and $n\ge2r+1$,
suppose $G-v$ has the balanced construction and
$d_G(v)\ge\lfloor n/2\rfloor$. Both parts of $G-v$ have at least
$r$ and at most $\lfloor n/2\rfloor$ vertices. By the lemma,
$N(v)$ lies in one part, and the degree bound forces $N(v)$ to equal
that part. Adding $v$ to the other part gives the balanced construction.

\section{The initial orders for \texorpdfstring{$r\ge5$}{r at least five}}\label{sec:initial}

We establish the balanced construction for graphs with at least
$U_r(n)$ edges at orders $4r-4$ and $4r-3$, first under degree
assumptions and then by induction on the order.

Let $r\ge5$ and retain the partition and notation of
Section~\ref{sec:decomp}. Write $n=2N+\varepsilon$ and put $a=N+m$.
Then $b=N+\varepsilon-m$ and $K=m(m-\varepsilon)$. Set $\zeta=1$ for even $r$ and
$\zeta=2$ for odd $r$, so $2f_r=2r^2+(\zeta-4)r$.

Suppose $2r+1\le n\le4r-3$ and $S\ge f_r$. Then $N\le2r-2$, and
$n\Delta\ge2e(G)$ gives
\[
 \Delta-\frac n2\ge \frac{2S-\varepsilon/2}{n}>\frac{r-2}{2},
\]
where the last inequality uses $2f_r\ge r(2r-3)$ and $n\le4r-3$.
Since $\Delta-n/2=r-1-q-m+\varepsilon/2$ and $\varepsilon\in\{0,1\}$, we obtain
$r\ge2(q+m)$. Also $\Delta\ge N>r-1$, so $b=\Delta-h>0$.

\begin{lemma}\label{lem:initialp}
Let $r\ge5$ and let $G$ be an $n$-vertex $F_r$-free graph satisfying
\[
 2r+1\le n\le4r-3,\qquad
 \delta(G)\ge\lfloor n/2\rfloor,\qquad e(G)\ge U_r(n).
\]
Then $J=G[A]$ in the partition of Section~\ref{sec:decomp}
has matching number at most $r-1$.
\end{lemma}
\begin{proof}
Suppose $p=r-1+k$ with $k\ge1$. Put $m_1=a-2r+2-\zeta$,
the excess of $a$ over the minimum order of an $f_r$-edge addition.
Since $a\ge2p$ and $N\le2r-2$, we have $m_1\ge2k-\zeta\ge0$
and $m-m_1\ge\zeta$. Since $2r-2+\zeta-b=2m-m_1-\varepsilon$, we have
$K-m_1(2r-2+\zeta-b)=(m-m_1)(m-m_1-\varepsilon)\ge0$. Thus
$K-e_B\ge m_1(2r-2+\zeta-b)-q(2q+1)$.
For $y\in B$, we have $\nu(G[N_A(y)])\le r-1$ and
$k\le m_y\le m+d_B(y)\le m+2q$. Hence $M\ge b$.
By~\eqref{eq:edgecaps} and $S\ge f_r$,
\begin{equation}\label{eq:initialmissing}
 M+2(K-e_B)\le (m_1-2q)(r-1)-q(m_1+\zeta)+2-\zeta .
\end{equation}

\emph{Case $m_1\le2q+2$.}
Substitute $b=2r-2+\zeta-(2m-m_1-\varepsilon)$ and the lower
bound on $K-e_B$ into~\eqref{eq:initialmissing} to bound $M-b$.
After substitution, the coefficient of $r$ in this upper bound is $m_1-2q-2\le0$. Using $r\ge2(q+m)$ gives
\[
 M-b\le -q(4m-m_1+\zeta)-2m_1(m-m_1+1-\varepsilon)-2m-\varepsilon+4-2\zeta<0 .
\]
The strict inequality follows from $m\ge m_1+\zeta\ge2k\ge2$.
This contradicts $M\ge b$.

\emph{Case $m_1\ge2q+3$.}
To count the edges of $J$ in the neighborhoods of vertices of $B$,
put, for $v\in A$,
\[
 L_v=\sum_{y\in N_B(v)}(d_{N_A(y)}(v)-r+1)_+ .
\]
Since $\nu(G[N_A(y)])\le r-1$, \eqref{eq:reduction} gives
\[
 e(G[N_A(y)])\le f_r+\sum_{v\in N_A(y)}(d_{N_A(y)}(v)-r+1)_+ .
\] At most
$\sum_{v\in A\setminus N_A(y)}d_A(v)$ edges of $J$ meet
$A\setminus N_A(y)$. Summing over $B$ gives
\begin{equation}\label{eq:rows}
 be_A\le bf_r+\sum_{v\in A}\bigl(L_v+d_A(v)m_v\bigr).
\end{equation}
Each summand in $L_v$ is at most $m_v$, since $d_A(v)\le r-1+m_v$.
If $r$ summands were positive, the corresponding $r$ vertices
of $N_B(v)$ would each have at least $r$ neighbors in $N_A(v)$.
Matching them in turn to distinct such neighbors would give a
matching of size $r$ in $G[N(v)]$. Thus
$L_v\le\min\{r-1,d_B(v)\}m_v$.

If $d_A(v)\le r-1+m+2q$, then $L_v+d_A(v)m_v\le(2r-2+m+2q)m_v$.
Otherwise put $\ell=d_A(v)-r+1-m-2q>0$. Restricting a maximum
matching of $J$ to $N_A(v)$ leaves at least
\[
 p-a+d_A(v)\ge \ell
\]
edges, since $a\le2r-2+m$ and $p\ge r$. In particular $\ell\le r-1$.
Keep $\ell-1$ of these matching edges. Each vertex of $N_B(v)$
misses at most $m+2q$ vertices in $A$, so it has at least
\[
 d_A(v)-(m+2q)-2(\ell-1)=r+1-\ell
\]
neighbors in $N_A(v)$ outside their endpoints. If $d_B(v)\ge
r+1-\ell$, we could match $r+1-\ell$ such vertices to distinct
available neighbors and extend the matching to size $r$.
Thus $L_v\le(r-\ell)m_v$. In both cases,
\[
 L_v+d_A(v)m_v\le(2r+m+2q-1)m_v .
\]
Put $c=2(2r-2+\zeta-b+q)$. Since $b\le2r-1-m$ and $m\ge m_1+\zeta$,
we have $c/2-q\ge m_1+1$, so $c>0$. Also, $\zeta\ge1$ gives
$2r+m+2q-1\le b+c$.
By~\eqref{eq:rows}, $e_A-M\le f_r+cM/b$, so $S\ge f_r$
gives $b(K-e_B)\le cM$. Using~\eqref{eq:initialmissing} and
$b=2r-2+\zeta+q-c/2$, we obtain
\[
 \begin{aligned}
 0\le cM-b(K-e_B)
 \le{}&(r-1)\bigl[c(m_1-2q)-2(K-e_B)\bigr]\\
      &-cq(m_1+\zeta)+c(2-\zeta)-(3c/2+\zeta+q)(K-e_B).
 \end{aligned}
\]
Using $c/2-q\ge m_1+1$ in the lower bound on $K-e_B$ gives
$c(m_1-2q)-2(K-e_B)\le2q(m_1-c+2q+1)\le0$.
It also gives $K-e_B\ge1$ because $m_1\ge2q+3$. Since
$3c/2+\zeta+q>c\ge c(2-\zeta)$, the right-hand side is negative.
\end{proof}

\Needspace{8\baselineskip}
\begin{lemma}\label{lem:initialstructure}
Let $r\ge5$ and let $G$ be an $n$-vertex $F_r$-free graph satisfying
\[
 2r+1\le n\le4r-3,\qquad
 \delta(G)\ge\lfloor n/2\rfloor,\qquad
 \Delta(G)\ge2r+1,\qquad e(G)\ge U_r(n).
\]
Then $G$ has the balanced construction and $e(G)=U_r(n)$.
\end{lemma}
\begin{proof}
Lemma~\ref{lem:initialp} gives $p\le r-1$. If $1\le q<(r-2)/2$,
then~\eqref{eq:triangle} gives $r=6$, $K=0$, and $a\ge13$.
The conditions $n\le21$ and $K=0$ imply $a\le11$, a contradiction.

Suppose $q\ge(r-2)/2$ and put $w=q+m$. If $m\ge0$, then
$r\ge2(q+m)$ gives $\Delta-a=h-2m+\varepsilon\ge q-1>0$.
For $m<0$, we again have $\Delta-a>0$. In this case, $G[B]$ has
at least $b-2q\ge h+3$ odd components by~\eqref{eq:cap}, and its
minimum degree is at least $-m$. Each component $C$ thus has
$w(C)\ge\lceil-m/2\rceil\ge1$. Consequently
$q\ge(h+3)\lceil-m/2\rceil\ge h+3$ and $-m(h+3)\le2q$.
In both cases $w\ge0$. Expanding~\eqref{eq:deficiency} with $S\ge f_r$ gives
\[
\begin{split}
 0 &\ge (b-2q)(\Delta-a)-2q-n\Delta+2(T(n)+f_r)\\
   &=2w(w-1)+h(1-m)-q-1+(\zeta-1)r
     +h(2r-2-N)+2w(1-\varepsilon).
\end{split}
\]
We may discard the last two terms, which are nonnegative.
For $m\ge0$, the remaining expression increases with $m$, since $w=q+m$ and $h\le q+1$.
At $m=0$ it is at least $2q^2-3q-1>0$. If $m<0$ and $h\ge1$,
then $w\ge q/2\ge2$ and $-hm\ge-m$, giving the lower bound
$2w^2-3w-1>0$.
If $m<0$ and $h=0$, then $q=r-1\le3w$. For odd $r$, we have
$w\ge2$ and the expression is at least $2w(w-1)>0$. For even
$r$, we have $w\ge3$, including at $r=6$ because
$3\lceil -m/2\rceil\le5$. The expression is then at least
$2w^2-5w-1>0$. We conclude that $q=0$.

Thus $B$ is independent, and~\eqref{eq:edgecaps} gives $K=0$
and $e_A=f_r+M$. Suppose $M>0$. By~\eqref{eq:ch}, at least $M$
edges must be deleted from $J$ to reduce its maximum degree to at
most $r-1$. This can be done in at most $\sum_{v\in A}(d_A(v)-r+1)_+\le M$
deletions, so $(d_A(v)-r+1)_+=m_v$ for all $v\in A$. The vertices
$v\in A$ with $m_v>0$ form an independent set, since deleting an edge between two
such vertices would reduce the sum by two in a single step.

Choose $v\in A$ with $m_v>0$. Every neighbor of $v$ in $A$
is adjacent to all of $B$. Since $d_A(v)>r-1$, the condition
$d_B(v)\ge r$ would give a matching of size $r$ in $G[N(v)]$.
Hence $d_B(v)\le r-1$, so $d_A(v)=r-1+m_v\ge b$. Since $K=0$ gives
$a\le b+1$, we have $d_A(v)=b=a-1$ and $d_B(v)=r-1$.
It follows that $v$ is the only vertex with $m_v>0$ in $A$,
so $m_v=M$ and $G[A\setminus\{v\}]$ has $f_r-r+1>0$ edges. Choose
one such edge. As $b=\Delta-r+1\ge r+2$, the $r-1$ neighbors of $v$ in
$B$ can be matched to distinct vertices of $A\setminus\{v\}$ outside
its endpoints. Together these edges form a matching of size $r$
in $G[N(v)]$, a contradiction.
Thus $M=0$, and $\Delta(J)\le r-1$ gives the balanced construction.
\end{proof}

\begin{lemma}\label{lem:initialdegree}
Let $r\ge5$ and let $G$ be an $n$-vertex $F_r$-free graph with
$2r+1\le n\le4r-3$. If $e(G)\ge T(n)+r^2+r+4-n$, then
$\Delta(G)\ge2r+1$.
\end{lemma}
\begin{proof}
Suppose $\Delta(G)\le\Delta_0=2r$. The deficit
$\mathcal E=n\Delta_0-2e(G)$ satisfies
\[
 0\le\mathcal E\le 2r-6+\frac{\varepsilon-(n-\Delta_0-2)^2}{2},
\]
by the edge bound and $2T(n)=(n^2-\varepsilon)/2$. The upper bound is less
than $n$ because $n\ge2r+1$. Subtracting it from $3\Delta_0+2-2n$
gives $((n-\Delta_0-4)^2+4-\varepsilon)/2>0$. Since
$\sum_v(\Delta_0-d_G(v))=\mathcal E<n$, some vertex $v$ has degree
$\Delta_0$. Any two vertices of $N(v)$ have degree sum at least
$2\Delta_0-\mathcal E$ in $G$, hence at least
$4\Delta_0-2n-\mathcal E>\Delta_0-2$ in $G[N(v)]$. A maximum matching
in this even-order neighborhood must be perfect, since two
unmatched vertices would have degree sum at most $\Delta_0-2$.
The perfect matching has size $r$, contradicting $F_r$-freeness.
\end{proof}

Set $n_0=3r+2-\theta$. We prove by induction
\begin{equation}\label{eq:prebound}
 \ex(n,F_r)\le U_r(n)+(n_0-n)_+
 \qquad(1\le n\le4r-3).
\end{equation}
For $n\le2r$, the bound follows from $\binom n2-T(n)\le r(r-1)$
and $f_r+n_0-2r=r(r-1)+3$. If the bound fails, let $n$ be the least
order at which it fails and choose an $F_r$-free graph $G$ with more than
$U_r(n)+(n_0-n)_+$ edges.
Applying~\eqref{eq:prebound} to $G-v$ for every $v$ gives
\[
 d_G(v)\ge U_r(n)-U_r(n-1)+1
              +(n_0-n)_+-(n_0-n+1)_+\ge\lfloor n/2\rfloor .
\]
Also $S\ge f_r+1+(n_0-n)_+\ge r^2+r+4-n$.
Lemmas~\ref{lem:initialdegree} and~\ref{lem:initialstructure}
give $S=f_r$, a contradiction.

Let $G$ be $F_r$-free with $n_0+1\le n\le4r-3$ and $e(G)\ge U_r(n)$.
Applying~\eqref{eq:prebound} to each $G-v$ gives
$\delta(G)\ge\lfloor n/2\rfloor$. The two values of $\theta$ give
$2r+1\le n_0+1\le4r-4$. Since $f_r\ge r^2+r+4-n$, the two lemmas
give the balanced construction, in particular at $4r-4$ and $4r-3$.

\section{An independent set and the local matching conditions}\label{sec:independence}
We use a large independent set $B$ to obtain the local conditions
in Lemma~\ref{lem:partition}. The following proposition does not
require $B$ to be independent.

\begin{proposition}\label{prop:cover}
Let $r\ge2$ and let $G$ be an $F_r$-free graph with a partition $A,B$.
Suppose each vertex of $B$ has at most $\delta(G)-|B|$ nonneighbors
in $A$. Then $X=\{v\in A:d_B(v)>r-1\}$ induces a graph of maximum
degree at most $r-1$.
\end{proposition}
\begin{proof}
Suppose $v\in X$ has $r$ neighbors in $X$. The bipartite graph
consisting of the edges between $N_A(v)$ and $N_B(v)$ has matching
number at most $r-1$, since it lies in $G[N(v)]$. By K\H{o}nig's
theorem it has a vertex cover of size at most $r-1$. Let $U_A$ and
$U_B$ be the uncovered vertices in the two parts. Since both $N_A(v)$ and $N_B(v)$ have at least $r$ vertices, $U_A$ and $U_B$ are nonempty.
There are no edges between them, so $|U_A|\le\delta(G)-|B|$ and
\[
 |U_B|\ge d_G(v)-r+1-|U_A|\ge |B|-(r-1) .
\]
Each vertex of $U_A$ therefore has at most $r-1$ neighbors in
$B$ and lies outside $X$. All $r$ chosen neighbors in $X$
must then belong to the cover, a contradiction.
\end{proof}

In particular, if $B$ is independent and $\delta(G)>n/2$, then
each vertex of $B$ has at most $n-|B|-\delta(G)\le\delta(G)-|B|$
nonneighbors in $A$, so the proposition applies.

For the rest of this section, let $r\ge3$ and suppose $G$ is $F_r$-free with
$\delta(G)\ge\lfloor n/2\rfloor+1$. Put $\sigma=2-\varepsilon\in\{1,2\}$.
For an independent set $B$, put $A=V(G)\setminus B$,
$X=\{v\in A:d_B(v)>r-1\}$, $L=A\setminus X$, and $Y=B\cup L$.
The minimum-degree hypothesis gives $2\delta(G)\ge n+\sigma$.

Let $v\in Y$ and write $s=d_B(v)\le r-1$. Suppose $|B|+\sigma\ge2r$,
and let $W\subseteq N_L(v)$ be such that each vertex of $W$ shares
at least $2(r-s)-1$ neighbors with $v$ in $A$. Then
\begin{equation}\label{eq:greedy}
 s+|W|+\nu(G[N_X(v)])\le r-1 .
\end{equation}
If the inequality fails, take a matching of size
$\min\{\nu(G[N_X(v)]),r-s\}$ in $G[N_X(v)]$ and choose exactly
$(r-s-\nu(G[N_X(v)]))_+$ vertices of $W$. There are enough by the failed
inequality. Match them to distinct common neighbors with $v$ in $A$,
extending the initial matching to $r-s$ edges. At each step, the endpoints of the
initial matching, the other chosen vertices, and the previously used
partners exclude at most $2(r-s)-2=2(r-1-s)$ candidates. Each neighbor of $v$ in $B$
shares at least $2\delta(G)-|A|-s\ge2r-s$ neighbors with $v$ in $A$.
Matching these $s$ neighbors to distinct unused vertices in $A$
excludes at most $2r-1-s$ candidates at each step and yields a
matching of size $r$ in $G[N(v)]$.
\Needspace{10\baselineskip}
\begin{lemma}\label{lem:alpha}
Let $r\ge3$ and let $G$ be $F_r$-free with $e(G)\ge U_r(n)$ and
$\delta(G)\ge D=\lfloor n/2\rfloor+1>r-1$. Thus $\sigma=2D-n$.
Let $B$ be an independent set of size $b\ge2r-\sigma$ and put
\[
 A=V(G)\setminus B,\quad L=\{v\in A:d_B(v)\le r-1\},\quad
 \mu=|A|-D,\quad \lambda=3r-3-2\sigma-b.
\]
Then $G$ has the balanced construction if
\[
 |L|<r-1\qquad\text{or}\qquad \mu\ge2\lambda+1.
\]
In particular, unless $G$ has the balanced construction,
$\alpha(G)\le\max\{2r-1-\sigma,3r-3-2\sigma\}$, which for $r\ge4$
gives $\alpha(G)\le3r-3-2\sigma$.
\end{lemma}
\begin{proof}
Since $B$ is nonempty and independent, $|A|\ge D$ and $\mu\ge0$.
The lower bound on $b$ gives $\lambda\le r-\sigma-3<r-1$.
Put $X=A\setminus L$ and $Y=B\cup L$.

\emph{The local condition on $Y$.}
For $v\in Y$ let $s_v=d_B(v)$ and $p_v=\nu(G[N_X(v)])$. We claim that
\begin{equation}\label{eq:oneside}
 d_Y(v)+p_v\le r-1\qquad(v\in Y).
\end{equation}
Order $L$ by nondecreasing $s_v$, breaking ties arbitrarily, and let
$i_v$ count the earlier neighbors of $v$ in $L$. For $w$ among them,
\[
 |N_A(v)\cap N_A(w)|\ge b+\sigma-s_v-s_w\ge2(r-s_v).
\]
Thus \eqref{eq:greedy} gives $s_v+i_v+p_v\le r-1$ on $L$.
Also $s_v+p_v\le r-1$ on $B$ by $F_r$-freeness.

If \eqref{eq:oneside} fails at $v$, take a matching of size $p_v$
in $G[N_X(v)]$ and choose $r-s_v-p_v$ neighbors in $L$.
Match them in the order fixed on $L$ to distinct common neighbors with $v$ in $A$,
avoiding the matching and all chosen vertices. At the step for $w$,
at most $p_v+p_w$ matching endpoints are adjacent to $w$, since at
most $p_w$ matching edges have both ends in $N_X(w)$. At most $i_w$
earlier chosen vertices are adjacent to $w$. The later chosen
vertices and the partners already assigned account for
$r-1-s_v-p_v$ vertices in total. Thus at most
\[
 p_w+i_w+r-1-s_v\le 2r-2-s_v-s_w<b+\sigma-s_v-s_w
\]
candidates are excluded. As in \eqref{eq:greedy}, the $s_v$ neighbors
in $B$ now extend this matching to size $r$, a contradiction.
By \eqref{eq:oneside} and $D>r-1$, we have $X\ne\varnothing$.

\emph{Case $|L|<r-1$.}
Proposition~\ref{prop:cover} gives $\Delta(G[X])\le r-1$.
Write $p_X=\nu(G[X])$ and $M'=|X||Y|-e(X,Y)$. Restricting a maximum
matching of $G[X]$ to $N_X(v)$ in \eqref{eq:oneside} gives
$|X|-d_X(v)\ge d_Y(v)+p_X-r+1$. Sum over $Y$ if $p_X\ge r-1$ and over $L$
otherwise. Since $B$ is independent,
\[
 M'\ge\begin{cases}
 2e_Y+(p_X-r+1)|Y|,&p_X\ge r-1,\\
 e_Y+(p_X-r+1)|L|,&p_X<r-1.
 \end{cases}
\]
For $p_X\ge r$ use $f(p_X,r-1)<f_r+2(r-1)(p_X-r+1)$ and $|Y|\ge2r-2$.
For $p_X<r-1$ use $f(p_X,r-1)\le f_r+(r-1)(p_X-r+1)$ and $|L|<r-1$.
Either gives $e(G)-T(n)\le f(p_X,r-1)+e_Y-M'<f_r$.
For $p_X=r-1$ equality forces $e_Y=M'=0$, $e_X=f_r$ and $|X||Y|=T(n)$.

\emph{Case $\mu\ge2\lambda+1$.}
We verify the local condition of Lemma~\ref{lem:partition} on $X$. For each $v\in X$, take a vertex cover of
size at most $r-1$ between $N_A(v)$ and $N_B(v)$ by K\H{o}nig's theorem.
Let $j_v$ count its vertices in $B$ and let $U_v$ be the uncovered
vertices of $N_A(v)$. An uncovered vertex of $N_B(v)$ exists and
misses all of $U_v$. With $\eta_v=r-1+\mu-d_A(v)$ we obtain
\[
 \mu-\eta_v+j_v\le |U_v|\le\mu,\qquad
 j_v\le\eta_v,\qquad d_B(v)\ge b+\sigma-r+1+\eta_v .
\]
If $d_X(x)+\nu(G[N_Y(x)])>r-1$ at some $x\in X$, take a maximum matching of
size $p$ in $G[N_Y(x)]$ and choose $r-p$ neighbors in $X$.
Let $t$ be the number of matching edges lying in $L$.
For a chosen vertex $y$, let $r_y=|B\setminus(N_B(x)\cup N_B(y))|$.
Then
\[
 |N_B(x)\cap N_B(y)|\ge r-1-\lambda+\eta_x+\eta_y+r_y.
\]
At most $p-t$ common neighbors in $B$ lie on the matching.
Hence at least
\[
 r-1-\lambda+\eta_x+\eta_y+r_y-(p-t)
\]
common neighbors in $B$ lie outside the matching.
If there are fewer than $r-p$ such neighbors, then
$\eta_x+\eta_y+r_y+t\le\lambda<r-1$. Since $r-1-\lambda>0$ and $j_v\le\eta_v$, the common neighborhood in $B$ contains
a vertex outside both covers, so $|U_x\cup U_y|\le\mu$. Hence
\[
 |U_x\cap U_y|\ge\mu-\eta_x-\eta_y+j_x+j_y .
\]
All neighbors in $B$ of this intersection belong to the two covers
or to the $r_y$ exceptional vertices. Since $j_x+j_y+r_y<r-1$,
the intersection lies in $L$. At most $j_x+j_y+r_y$ matching edges from $B$ meet this
intersection, since their ends in $B$ are distinct. The $t$ edges
in $L$ use at most $2t$ further vertices. Consequently, at least
\[
 \begin{aligned}
 &\mu-\eta_x-\eta_y+j_x+j_y-(j_x+j_y+r_y)-2t\\
 &\qquad=\mu-\eta_x-\eta_y-r_y-2t
 \end{aligned}
\]
vertices of $U_x\cap U_y\subseteq L$ lie outside the matching.
These vertices are common neighbors of $x$ and $y$ and are disjoint
from the available common neighbors in $B$. Adding the two bounds gives
\[
 r-1-p+\mu-\lambda-t\ge r-p,
\]
since $\mu\ge2\lambda+1$ and $t\le\lambda$ in this case.
Thus each chosen vertex has at least $r-p$ available partners in
$Y$, outside the original matching. At each step at most $r-1-p$
partners have already been used. We obtain a matching of size $r$
in $G[N(x)]$, a contradiction.
Lemma~\ref{lem:partition} now applies.

\emph{The independence bound.}
Take $B$ maximum. If
$b>\max\{2r-1-\sigma,3r-3-2\sigma\}$, then $b\ge2r-\sigma$
and $\lambda<0$. Since $\mu\ge0$, the second sufficient
condition holds. For $r\ge4$ we have
$3r-3-2\sigma\ge2r-1-\sigma$.
\end{proof}

\section{The induction beyond the initial orders}\label{sec:induction}

Fix $r\ge5$. Suppose an $F_r$-free graph of order $n\ge4r-4$ with
$e(G)\ge U_r(n)$ does not have the balanced construction, and
choose such a graph $G$ of minimum order. Section~\ref{sec:initial}
gives $n\ge4r-2$.
If $d_G(v)\le\lfloor n/2\rfloor$, then
$e(G-v)\ge U_r(n-1)$ by $U_r(n)-U_r(n-1)=\lfloor n/2\rfloor$.
Since $n-1\ge4r-3$, the minimality of $n$ forces the balanced
construction for $G-v$.
Thus $e(G-v)=U_r(n-1)$ and $d_G(v)=\lfloor n/2\rfloor$.
Lemma~\ref{lem:extension} gives the same construction for $G$.
Consequently
\[
 \delta(G)\ge D=\lfloor n/2\rfloor+1\ge2r .
\]
Use the partition and notation of Section~\ref{sec:decomp}.
With $\sigma=2D-n$ as above, put $m=a-D$ throughout this section.
This replaces the local definition $m=a-\lfloor n/2\rfloor$
in Section~\ref{sec:initial}. Thus $a-b=2m+\sigma$, and
\[
 K=\left\lfloor (a-b)^2/4\right\rfloor=m^2+\sigma m+\sigma-1 .
\]
We first show $a\ge D$. Suppose $m<0$. In this case the minimum degree forces
every component of $G[B]$ to have at least two vertices.
Within this case put $s=b-a\ge0$ and $w_0=\lfloor s/4\rfloor+1$.
Every vertex of $B$ has at least $\lfloor s/2\rfloor+1$ neighbors
in $B$, so each component $C$ of $G[B]$ satisfies $w(C)\ge w_0$.
As $|V(C)|\le2w(C)+1$, we have $b\le(2+1/w_0)q$. Together with
$2b-s=n\ge4r-2$, this gives $q\ge w_0(2h+1+s/2)$.

Using $\Delta-a=h+s$ in~\eqref{eq:deficiency} yields
$2S\le ah+2q(h+s+1)-2K$. Substituting $a=b-s\le(2+1/w_0)q-s$ gives
\[
 (r-1)^2-S\ge q\left(q-\frac{h}{2w_0}-s-1\right)+h^2+\frac{sh}{2}+K .
\]
If $w_0\ge2$, then the bracket is at least
$(2w_0-1/(2w_0))h+w_0-1+(w_0/2-1)s>0$.
If $w_0=1$, then $s\le3$ and $q\ge2h+1+\lceil s/2\rceil$.
If $h\ge1$, the bracket is at least $3h/2-\lfloor s/2\rfloor>0$.
If $h=0$, it is nonnegative since $q=r-1\ge4$ and $s\le3$.
Thus $S\le (r-1)^2<f_r$.

Hence $m\ge0$. Since $\Delta=b+h\ge D$, we have
$h\ge m+\sigma$ and $b\ge D-r+1+q>h$. The degree sum gives
\[
 S\le n(b+h)/2-ab-K=hb-(a-b)(b-h)/2-K\le hb .
\]
Since $S\ge f_r>3(r-1)^2/4\ge3q(r-1-q)$, we have $b>3q$.
By \eqref{eq:cap} and the observation following it, $G[B]$ has an isolated vertex. The vertices left
unmatched by a maximum matching in $G[B]$ form an independent set
of size at least $b-2q$. Lemma~\ref{lem:alpha} therefore gives
\begin{equation}\label{eq:ubound}
 b-2q\le\alpha(G)\le3r-3-2\sigma .
\end{equation}
The degree deficit in $A$ is
\[
 \mathcal E_A=\sum_{v\in A}\bigl(\Delta-d_G(v)\bigr)
            =ah+M-2e_A .
\]
Then
\begin{equation}\label{eq:master}
 \mathcal E_A+M=ah-2(S+K)+2e_B .
\end{equation}

\subsection{Local matching bounds and the case \texorpdfstring{$p\le r-1$}{p at most r minus one}}\label{sec:localmatching}

We first derive an edge bound for arbitrary $p$, to be used in
establishing the hypotheses of Lemma~\ref{lem:local}.
For $y\in B$, we have $d_B(y)-m_y\le\min\{d_B(y),\Delta-a\}$.
If $\Delta\ge a$, summing over the components of $G[B]$ and
applying~\eqref{eq:clip} gives $2e_B-M\le2q(\Delta-a+1)$.
If $\Delta<a$, the same bound follows from
$2e_B-M\le b(\Delta-a)$ and $b>3q$. Substituting
$\Delta-a=h-2m-\sigma$ and using $2e_A-M\le ah$ gives
\begin{equation}\label{eq:slow}
 S-(r-1)^2\le (a-2r+2)h/2-q^2-q(2m+\sigma-1)-K .
\end{equation}

For each $y\in B$, the minimum-degree bound gives
$a-m_y+d_B(y)=d_G(y)\ge a-m$, so $m_y\le m+d_B(y)$.
Consequently, distinct $y,w\in B$ have at least
\[
 a-m_y-m_w\ge b+\sigma-d_B(y)-d_B(w)
\]
common neighbors in $A$. If $b+\sigma\ge2r+2q$, this bound is at least
$2r-d_B(y)$ by $d_B(w)\le2q$. Hence \eqref{eq:localB} holds
throughout $B$ if also $\Delta(G[B])\le r-1$.

Suppose $q\ge(r-2)/2$. By~\eqref{eq:slow} and $S\ge (r-1)^2+\theta$,
\begin{equation}\label{eq:highH}
 h(b+\sigma-2r+2)\ge 2q^2+2q(\sigma-1)+2K+2\theta+(6q-2r+2)m .
\end{equation}
If $q\ge (r-1)/2$, then $\theta\ge h$ and
\[
 2q^2-(4q-r+1)h=(2q-r+1)(3q-r+1)\ge0.
\]
Using these inequalities in~\eqref{eq:highH} gives
$h(b+\sigma-2r+2)\ge (4q-r+3)h$. Since $h>0$, we have
$b+\sigma\ge r+4q+1$.
Every pair of distinct vertices $y,w\in B$ therefore has at least
$b+\sigma-d_B(y)-d_B(w)\ge r+1$ common neighbors in $A$.
It follows that $\Delta(G[B])\le r-1$. We also have
$b+\sigma\ge2r+2q$, so~\eqref{eq:localB} holds throughout $B$.

It remains to consider $r=2q+2$ in the range $q\ge(r-2)/2$. Here
$\Delta(G[B])\le2q<r-1$. In~\eqref{eq:highH}, the right-hand side
minus $(2q+1)h$ is
\[
 -1-q+2q(\sigma-1)+2K+(2q-2)m.
\]
This is positive if $m\ge1$, since $q\ge2$ and $K\ge2$, and
also if $m=0$ and $\sigma=2$. In these cases $b+\sigma\ge2r+2q$.
If $m=0$ and $\sigma=1$, \eqref{eq:slow} gives $b\ge3r-5$.
When $b=3r-5$, we have $\Delta-a=q$ and equality in~\eqref{eq:slow}.
In particular, the bound on $2e_B-M$ is attained. Every nontrivial component $C$ must therefore attain equality
in~\eqref{eq:clip} with $x=q$. The equality condition there gives
$C=K_{q+1}$ and $2w(C)=q$. The bound on $d_B(y)-m_y$ is then
attained only if $m_y=0$ throughout $C$. Equality also gives $m_y=0$ at each isolated vertex.
Hence $M=0$ and $p\le r-1$. Each nontrivial component contributes
$(q+1)w(C)$ edges, so
\[
 S\le f(r-1,h)+q(q+1)\le r(r-1)-q^2<f_r.
\]
If $r=2q+2$, $m=0$, $\sigma=1$, and $b=3r-4$, then $a=3r-3$.
An isolated vertex of $G[B]$ is adjacent to all of $A$, so $p\le r-1$. The bound
$m_y\ge p-r+1+d_B(y)$ holds if $m_y=d_B(y)$. If $m_y<d_B(y)$,
each neighbor $w$ of $y$ in $B$ satisfies $m_w\le d_B(w)\le r-2$.
Hence $y,w$ share at least $2r-d_B(y)$ neighbors in $A$,
and~\eqref{eq:localB} gives the bound. Thus for $q\ge(r-2)/2$,
we have $m_y\ge p-r+1+d_B(y)$ throughout $B$, and $b+\sigma\ge2r+2q$
when $p\ge r$.

For $q\ge(r-2)/2$ and $p\le r-1$, take a barrier
$Z$ of $J$ and put $t=p-|Z|$, so $0\le t\le r-1$.
If $t\ge1$, Lemma~\ref{lem:split} gives $S\le (r-1)^2+1<f_r$.
If $t=0$, then $R=A\setminus Z$ is independent, so counting
edges meeting $Z$ gives
\[
 S\le |Z|h+f(q,r-1)-K\le (r-1)^2+\lfloor (r-1)/2\rfloor-K .
\]
Since $q<r-1$, the formula for $f(q,r-1)$ in~\eqref{eq:ch}
shows that $S\ge f_r$ requires even $r$,
$q\ge r/2$, $|Z|=p=r-1$, and $K=0$. Hence $m=0$ and
$M\ge2e_B$ by the bound on $m_y$. By~\eqref{eq:ubound},
$a=b+\sigma\le3r+2q-3$. Summing the degrees in $A$ gives
\[
 S\le e_A-M/2\le ah/2\le(3r+2q-3)(r-1-q)/2\le (r-1)^2,
\]
where $2(r-1)^2-(3r+2q-3)(r-1-q)=(2q-r+1)(r-1+q)\ge0$. This contradicts $S\ge f_r$.

Finally suppose $p\le r-1$ and $q<(r-2)/2$. If $q>0$,
\eqref{eq:triangle} gives $K=0$ and $\delta(G)<a$.
But $K=0$ implies $m=0$ and hence $\delta(G)\ge a$.
Thus $q=0$, and~\eqref{eq:edgecaps} forces $K=0$ and
$e_A-M=f_r$. The part $B$ is independent, and $\delta(G)\ge a$
implies that every vertex of $B$ is adjacent to all of $A$.
Hence $M=0$ and $\Delta(J)\le h=r-1$. Together with $p\le r-1$
and $e_A=f_r$, this gives the balanced construction.

\subsection{Missing edges when \texorpdfstring{$p\ge r$}{p at least r}}

Put $k=p-r+1\ge1$. An isolated vertex of $G[B]$ misses at least $k$
vertices in $A$ by the matching bound in its neighborhood, and at
most $m$ by the minimum degree. Thus $1\le k\le m$.

\emph{Bounding the order of $B$.}
We claim that
\begin{equation}\label{eq:offset}
 b+\sigma\le2r+2q-1,\qquad q<(r-2)/2.
\end{equation}
Suppose $b+\sigma\ge2r+2q$. Choose one vertex from each component of
$G[B]$ to form an independent set $B'$. Put $\tau=|B\setminus B'|$
and $A'=V(G)\setminus B'$. We have $\tau=\sum_C(|V(C)|-1)\le2q$
by~\eqref{eq:cap}, so $|B'|\ge b-2q\ge2r-\sigma$.
Let $L'=\{v\in A':d_{B'}(v)\le r-1\}$. Apply Lemma~\ref{lem:alpha}
with $\mu=m+\tau$ and $\lambda=3r-3-2\sigma-b+\tau$.
Both sufficient conditions must fail, so $|L'|\ge r-1$ and
$\mu\le2\lambda$. Hence
\[
 b+2\sigma\le 3r-3+\frac{\tau-m}{2}\le3r-3+q-\tfrac12
\]
by $\tau\le2q$ and $m\ge k\ge1$.

We have $\Delta(G[B])\le r-1$ by Section~\ref{sec:localmatching}
when $q\ge(r-2)/2$ and by~\eqref{eq:cap} otherwise. Hence
\eqref{eq:localB} holds throughout $B$, since $b+\sigma\ge2r+2q$.
Summing it and using~\eqref{eq:master} gives
\begin{equation}\label{eq:largeM}
 bk\le M-2e_B\le ah-2(f_r+K).
\end{equation}

By the choice of $B'$, we have $B\setminus B'\subseteq L'$
and $\sum_{y\in B'}d_B(y)\le\tau$. By~\eqref{eq:localB}, at
least $\tau k+2e_B-\tau\ge2e_B$ edges are missing between
$B\setminus B'$ and $A$. Each of the $|L'|-\tau$ vertices of $L'\cap A$
misses at least $|B'|-r+1$ vertices of $B'$. These two sets of missing
edges are disjoint, giving
\[
 (|L'|-\tau)(|B'|-r+1)\le M-2e_B\le ah-2(f_r+K).
\]

In particular $b+\sigma<3r-3+q$, so integrality gives
$3r+2q-3-b-\sigma\ge q+1$.
Using $\sigma^2=3\sigma-2$, $h=r-1-q$ and $2\theta>(2-\sigma)/2$,
we obtain
\begin{align*}
 &(r-2q-1)(b-2q-r+1)-\bigl[ah-2(f_r+K)\bigr]\\
 &\quad=2(m-h/2+\sigma/2)^2+\tfrac12 h(r-3q-1)\\
 &\qquad\quad+\sigma q+2\theta-(2-\sigma)/2+q(3r+2q-3-b-\sigma)\\
 &\quad\ge2(m-h/2+\sigma/2)^2+\tfrac12(r-2q-1)^2+\tfrac12q^2\\
 &\qquad\quad+(\sigma+1)q+2\theta-(2-\sigma)/2>0.
\end{align*}
Hence $(r-2q-1)(b-2q-r+1)>ah-2(f_r+K)\ge bk>0$.
As $b-2q-r+1>0$, we have $r-2q-1>0$. But $|L'|\ge r-1$ and
$\tau\le2q$ give
\[
 M-2e_B\ge (|L'|-\tau)(|B'|-r+1)
 \ge(r-2q-1)(b-2q-r+1)>ah-2(f_r+K),
\]
a contradiction. This proves the first assertion of~\eqref{eq:offset}.
The second follows from the implication
$q\ge(r-2)/2,\ p\ge r\Rightarrow b+\sigma\ge2r+2q$ in
Section~\ref{sec:localmatching}.

\emph{Bounding the degree deficit in $A$.}
Let $j=a-2p$ be the number of vertices left unmatched by a
maximum matching of $G[A]$, and put
\[
 \mathcal R_B=2e_B-(M-bk).
\]
Here $M-bk=\sum_{y\in B}(m_y-k)$; note that $\mathcal R_B$ may
be negative. Since $2S\ge r(2r-3)$,
\eqref{eq:master} gives
\begin{equation}\label{eq:H}
 0\le\mathcal E_A\le ah-r(2r-3)-2K-bk+\mathcal R_B .
\end{equation}
Substituting $a=2r+2k+j-2$ yields
\[
 hj+\mathcal R_B\ge2(r-1)q+r-2+2qk+2K+(b-2r+2)k>2(r-1)q ,
\]
as $b\ge2r-m-\sigma$ and $m\ge k$ give
$2K+(b-2r+2)k\ge k^2+3k$.

Let $B_0=\{y\in B:m_y<k+j\}$ and let $X$ consist of the
nonisolated vertices of $G[B]$ outside $B_0$. Write $x=|X|$.
We claim that $d_{B_0}(y)\le m_y-k$ for each $y\in B_0$. Otherwise
each $w\in N_{B_0}(y)$ has at least
\[
 a-m_y-m_w\ge2r-1-(m_y-k)\ge2r-d_{B_0}(y)
\]
common neighbors with $y$ in $A$, since $m_w\le k+j-1$.
Since $d_{B_0}(y)\le2q<r-1$, applying Lemma~\ref{lem:local} to $A,B_0$
gives $m_y\ge k+d_{B_0}(y)$, a contradiction.

Thus $2e_{B_0}\le\sum_{y\in B_0}(m_y-k)$. For each nontrivial component
$C_i$ of $G[B]$, put $w_i=w(C_i)$ and $x_i=|V(C_i)\cap X|$.
By~\eqref{eq:cap}, $x-x_i\le3(q-w_i)$, so $4w_i-x_i\le4q-x$.
Since $m_y-k\ge j$ on $X$, we have
$\mathcal R_B+jx\le2(e_B-e_{B_0})$. The edges counted in
$e_B-e_{B_0}$ have at least one endpoint in $X$.
Counting edges within $X$ and between $X$ and $B_0$ gives
\[
 \begin{aligned}
 2(e_B-e_{B_0})&\le2\sum_i\left[\binom{x_i}{2}
             +x_i(|V(C_i)|-x_i)\right]\\
 &\le\sum_i x_i(4w_i+1-x_i)\le x(4q+1-x).
 \end{aligned}
\]
Also $\mathcal R_B+jx\le2e_B\le2q(2q+1)$. Hence
$(h-x)j>2q(r-2q-2)\ge0$, so $x<h$. As $x$ is integral,
$x(2q+1-x)\le q(q+1)\le2q^2$. Consequently
\[
 2(r-1)q<hj+\mathcal R_B\le2qh+(h-x)(j-2q)+x(2q+1-x)
 \le2(r-1)q+(h-x)(j-2q).
\]
Hence $j\ge2q+1$. Put $\ell=j-2q-1$.
As $a=b+2m+\sigma$ and $j=a-2r-2k+2$, \eqref{eq:offset} gives
$m\ge k+\ell/2$. Also
\[
 \mathcal R_B\le x(2q-\ell-x)\le(q-\ell/2)_+^2\le q^2 .
\]
To bound the two loss terms in~\eqref{eq:H}, use $b=a-2m-\sigma$:
\begin{align*}
 2K+bk&=ak+2m(m+1-k)-k+(\sigma-1)(2m+2-k)\\
      &\ge ak+2(k+\ell/2)(1+\ell/2)-k .
\end{align*}
Here $\sigma\ge1$ and $m\ge k+\ell/2$.
Substituting this and $a=2r+2k+2q+\ell-1$ into~\eqref{eq:H} gives
\begin{equation}\label{eq:deficit_upper}
 \begin{aligned}
 \mathcal E_A\le{}&\ell(r-3q-2k-2)-2(\ell/2-q)^2\\
                   &-2k^2-4kq-2k-q+1+\mathcal R_B .
 \end{aligned}
\end{equation}
Since $\mathcal R_B\le(q-\ell/2)_+^2\le(\ell/2-q)^2$ and $k\ge1$,
\[
 0\le\mathcal E_A
 \le\ell(r-3q-2k-2)-(\ell/2-q)^2-2k^2-4kq-2k-q+1
 <\ell(r-3q-2k-2).
\]
Both factors on the right are integers and $\ell\ge0$. Hence
\begin{equation}\label{eq:dk}
 \ell\ge1,\qquad r\ge3q+2k+3 .
\end{equation}
Since $\ell\ge1$ and $x$ is integral,
\begin{equation}\label{eq:integerB}
 \mathcal R_B\le x(2q-1-x)
 =q(q-1)-(x-q)(x-q+1)\le q(q-1).
\end{equation}

\subsection{Comparing the two barriers}

Choose a barrier $Z$ of $J=G[A]$ of maximum cardinality. Put
\[
 R=A\setminus Z,\qquad z=|Z|,\qquad t=p-z,\qquad s=|R|=r-1+k+j+t .
\]
The barriers $W,Z$ thus give parallel component bounds by~\eqref{eq:tb}:
\[
 \sum_{C\text{ in }G[B]}w(C)\le q=r-1-h,\qquad
 \sum_{C\text{ in }G[R]}w(C)=t=p-z.
\]
Thus $e_R\le t(2t+1)$, as in
\eqref{eq:cap}, and there are $s-2t=j+z$ odd components. Choose one vertex from each odd component.
The sum of their degrees in $G[R]$ is at most $2t$.
Each such vertex has at most $b+z$ neighbors outside $R$, whence
\[
 (j+z)(h-z)-2t\le\mathcal E_A .
\]
Using~\eqref{eq:deficit_upper}, $z+t=r-1+k$ and $j=2q+1+\ell$,
we directly compare the lower and upper bounds on $\mathcal E_A$:
\begin{equation}\label{eq:barriercompare}
 \begin{aligned}
 0&\ge 2\bigl[(j+z)(h-z)-2t-\mathcal E_A\bigr]\\
  &\ge (z+2q-1)(3t-r+k-q+1)+(\ell+2k+1-z)^2\\
  &\qquad+(q+1)z-(q+3)-2(\mathcal R_B-q^2).
 \end{aligned}
\end{equation}

We claim that
\begin{equation}\label{eq:linear}
 3t\le r-k+q-2 .
\end{equation}
First suppose $z=q=0$. Since $Z$ has maximum cardinality among
the barriers of $J$, we have $\nu(J-v)=p$ for every $v\in A$. Indeed, if
$\nu(J-v)=p-1$, adjoining $v$ to any barrier of $J-v$ would give a
nonempty barrier of $J$ by~\eqref{eq:tb}. Each $y\in B$ misses at
least $k\ge1$ vertices of $A$. Deleting one such vertex preserves the matching number, so $r-1\ge\nu(G[N_A(y)])\ge p-m_y+1$.
Thus $\mathcal R_B\le-b$ since $e_B=0$. Now $t=r-1+k$ and
$\ell\ge1$, so~\eqref{eq:barriercompare} yields
\[
 0\ge 2(b-r+1)+(2k+2)^2-4k-3>0,
\]
as $b>r-1$. This excludes $z=q=0$.

In all remaining cases $z+2q-1\ge0$. By integrality,
\[
 z+(\ell+2k+1-z)^2\ge\ell+2k+1\ge4 .
\]
Indeed, the square of an integer is at least that integer.
Using this bound and~\eqref{eq:integerB} in~\eqref{eq:barriercompare} gives
\[
 (z+2q-1)(3t-r+k-q+1)
 \le q+3-4-qz-2q=-qz-q-1<0 .
\]
In particular $(z,q)=(1,0)$ is impossible. The first factor is
therefore positive and the second is an integer at most $-1$.
Thus~\eqref{eq:linear} holds; in particular, $t<r-1$ and $z=r-1+k-t>k$.

\subsection{Moving vertices of the second barrier}

The two estimates below bound the edge count after transfer and
ensure the degree condition in Lemma~\ref{lem:joint}, respectively.
Since $r-1-b+s=2m+\sigma+t-k>0$, \eqref{eq:dk} gives
\begin{align*}
 e_B-q(z-k)&\le q(2q+t-r+2)\le q(t-q-2),\\
 (\mathcal R_B-qz-k(r-1-b+s))/2&\le q(q-z)/2\le q(t-q-2).
\end{align*}
The last inequality is equivalent, for $q>0$, to
$r+k+t\ge3q+5$, which follows from~\eqref{eq:dk}.
Adding $e_R-t(r-1-k)$ to either expression gives at most
\begin{equation}\label{eq:both}
 \begin{aligned}
 t(2t+k-r+2)+q(t-q-2)
 &=t(3t-r+k-q+2)-(t-q)^2-2q\\
 &\le -(t-q)^2-2q
 \end{aligned}
\end{equation}
by~\eqref{eq:linear} and $t\ge0$.

Put $M_R=bs-e(B,R)$. Transferring $k$ vertices from $A$ to $B$
changes the loss in the bipartite edge count from $K$ to
\[
 K'=T(n)-(a-k)(b+k)=\lfloor(a-b-2k)^2/4\rfloor .
\]
Since $b-s=z-(a-b)$ and $K'=K-k(a-b)+k^2$, we have
\[
 e_R+(r-1)z-k(b-s)-K=(r-1)^2+e_R-t(r-1-k)-K' .
\]
Let $Y$ consist of the $k$ vertices of $Z$ with largest degree in
$R$, breaking ties arbitrarily, and put $W'=Z\setminus Y$.
Then $1\le |W'|=r-1-t\le r-1$. The degree sum in $Z$ gives
\[
 \sum_{v\in Z}(\Delta-d_G(v))=zh+M-M_R-2e_Z-e(Z,R).
\]
Combining this with $S=e_B+e_R+e_Z+e(Z,R)-M-K$ eliminates $e_Z$.
Since $M-2e_B=bk-\mathcal R_B$, we have
\[
 \begin{aligned}
 e(Z,R)-M_R={}&2(S-e_R+K)+bk-\mathcal R_B-zh\\
              &+\sum_{v\in Z}(\Delta-d_G(v)).
 \end{aligned}
\]
Subtract $e(Y,R)$ and $(r-1)|W'|$. Using $e(Y,R)\le ks$,
$|W'|=z-k$, nonnegative degree deficits and the identity for $K'$, we obtain
\begin{align*}
 &e(W',R)-(r-1)|W'|-M_R\\
 &\quad\ge2(S-e_R+K)+bk-\mathcal R_B-zh-ks-(r-1)(z-k)\\
 &\quad=2(S-(r-1)^2+K')-2\left[e_R-t(r-1-k)
               +\frac{\mathcal R_B-qz-k(r-1-b+s)}{2}\right]\\
 &\quad\ge2\bigl(\theta+K'+(t-q)^2+2q\bigr)>0 ,
\end{align*}
where the last inequality uses $S\ge f_r$ and~\eqref{eq:both}
applied to the second estimate above.
By the choice of $Y$ and $|W'|\le r-1$, every $v\in Y$ satisfies
$d_R(v)\ge e(W',R)/|W'|>r-1+M_R/|W'|\ge r-1+M_R/(r-1)$.

We have $1\le k\le r-1$ by~\eqref{eq:dk} and $s=r-1+k+j+t\ge r-1+k$.
Apply Lemma~\ref{lem:joint} to $B,R,Y$. The edges meeting $W'$ number
at most $|W'|\Delta-e_{W'}$. Adding these two bounds gives
\[
 e(G)\le e_B+e_R+(b+k)s+k(r-1)-e_Y+(z-k)(b+h)-e_{W'} .
\]
Subtracting $ab+K$, dropping $-e_Y-e_{W'}$ and applying~\eqref{eq:both}
to the first estimate gives
\[
 \begin{aligned}
 S&\le (r-1)^2-K'+e_R-t(r-1-k)+e_B-q(z-k)\\
  &\le (r-1)^2-K'-(t-q)^2-2q<f_r ,
 \end{aligned}
\]
contrary to $S\ge f_r$ (since $K'\ge0$ and $\theta>0$).

Together with Section~\ref{sec:initial}, this shows that for $r\ge5$,
every $F_r$-free graph of order $n\ge4r-4$ with at least $U_r(n)$
edges has the balanced construction. The order $n=n_*(r)-1$ is
$4r-4$ for even $r$ and $4r-2$ for odd $r$, so it lies in this range.
Each balanced part then has size $\lceil2f_r/(r-1)\rceil-1$, so an
$F_r$-free graph has at most $U_r(n)-1$ edges. The constructions in
Section~\ref{sec:prelim} attain this bound and give $U_r(n)$ edges
for every $n\ge n_*(r)$.

\section{The cases \texorpdfstring{$r\le4$}{r at most four}}\label{sec:small}

Mantel's theorem~\cite{Mantel} settles $r=1$. For $r=2$, Erd\H{o}s et al.~\cite[Theorem~3.2]{EFGG} proved $\ex(n,F_2)=U_2(n)$ for $n\ge5$,
and $K_4$ gives $\ex(4,F_2)=6$. For $n=5$, the complement
of an extremal graph has three edges. Up to isolated vertices,
it is $K_3$, $K_{1,3}$, $P_4$, or $P_3\dotcup K_2$. If the
complement consists of $P_4$ and an isolated vertex, the neighborhood
of that vertex in $G$ contains a matching of size two. The other
complements give $K_{2,3}$ with one edge added in either part, or
$K_4$ with a pendant vertex. All three graphs are $F_2$-free.

For an extremal $F_2$-free graph $G$ on $n\ge6$ vertices, the
bound at order $n-1$ and the degree sum give
$\delta(G)=\lfloor n/2\rfloor$. Deleting a minimum-degree vertex
leaves an extremal graph. At $n=6$, that graph has minimum degree at least $\delta(G)-1=2$, excluding $K_4$ with a pendant vertex. Induction
using Lemma~\ref{lem:extension} gives the balanced construction.

Let $r=3$ or $4$. At $n=2r+1$, we have $\ex(n,F_r)=2r^2-1$
\cite[Section~2]{EFGG}. If an $F_r$-free graph $G$ has
$\Delta(G)\le2r-1$, the degree sum gives the upper bound.
Otherwise a vertex $v$ is adjacent to all others. A barrier of
$G-v$ of size $j$ satisfies $0\le j\le r-1$ and leaves components
$C$ with $\sum_C w(C)\le r-1-j$. Hence
\[
 e(G)\le 2r+\binom j2+j(2r-j)+(r-1-j)(2(r-1-j)+1).
\]
The right-hand side is convex in $j$, and its values
$2r^2-r+1$ and $(3r^2+r)/2$ at $0$ and $r-1$ are at most
$2r^2-1$ for $r=3,4$. Deleting a matching of size $r$ and one edge
incident with its unmatched vertex from $K_{2r+1}$ attains the bound.
The resulting graph is $F_r$-free since its maximum degree is $2r-1$.

For $2r+1\le n<n_*(r)$ the values are
\begin{center}
\begin{tabular}{@{}cll@{}}
\toprule
$r$ & $n$ & $\ex(n,F_r)$ \\
\midrule
3 & $7,8,9,10$ & $17,20,25,30$ \\
4 & $9,10,11,12$ & $31,35,39,45$ \\
\bottomrule
\end{tabular}
\end{center}
For $r=3$ and $n=8,9,10$, add the edges of $C_4$, $C_5$, and
$2K_3$ within a largest part of $K_{4,4}$, $K_{5,4}$, and $K_{6,4}$,
respectively. For $r=4$ and $n=10$, delete the edges of a Hamilton
cycle from $K_{10}$ to obtain maximum degree seven. For $r=4$
and $n=11,12$, add $K_{3,3}$ and $K_{3,3}$ with one subdivided
edge within the larger part of $K_{6,5}$ and $K_{7,5}$, respectively.
Each added graph has maximum degree and matching number at most
$r-1$. For $n\ge n_*(r)$, Section~\ref{sec:prelim} gives the lower bound.

We prove the six remaining upper bounds below the threshold,
then the bound and equality structure at and above it, by induction
on $n$. Let $G$ be an $n$-vertex $F_r$-free graph.
For $2r+2\le n<n_*(r)$, let $E$ be one more than the entry at order
$n$ and suppose $e(G)\ge E$. Applying induction after deleting a
minimum-degree vertex gives $\delta(G)\ge\delta_0$, where
$\delta_0$ is $E$ minus the entry at order $n-1$. Thus
$\delta_0=4,6,6$ for $(r,n)=(3,8),(3,9),(3,10)$ and
$\delta_0=5,5,7$ for $(r,n)=(4,10),(4,11),(4,12)$.
For $n\ge n_*(r)$, set $E=U_r(n)$ and suppose that $e(G)\ge E$
but $G$ does not have the balanced construction. We have $\delta(G)\ge\delta_0=\lfloor n/2\rfloor+1$.
At $n=n_*(r)$, this follows by applying $\ex(n-1,F_r)=U_r(n-1)-1$
to $G-v$ for each $v$. At larger orders, $d_G(v)\le\lfloor n/2\rfloor$
would give $e(G-v)\ge U_r(n-1)$. Induction gives the balanced
construction for $G-v$ and forces $d_G(v)=\lfloor n/2\rfloor$,
so Lemma~\ref{lem:extension} gives the balanced construction for $G$.

Use the partition of Section~\ref{sec:decomp}. For $n\ge n_*(r)$,
Lemma~\ref{lem:alpha} gives
$\alpha(G)\le3r-5+\varepsilon$. The vertices left unmatched by maximum
matchings in the neighborhood of a vertex of degree $\Delta$ and
in $G[B]$ give independent sets of sizes at least $\Delta-2r+2$
and $b-2q$, respectively.
Thus $\Delta\le5r-7+\varepsilon$ and $b-2q\le3r-5+\varepsilon$.

For component orders $s_i$ in $G[B]$, we have
\begin{equation}\label{eq:smallcheck}
 s_i\ge\max\{1,\delta_0-a+1\},\qquad
 \sum_i\lfloor s_i/2\rfloor\le q,\qquad
 \sum_i s_i(\Delta-a-s_i+1)_+\le n\Delta-2E .
\end{equation}
Since each vertex in a component of order $s_i$ has degree at most
$a+s_i-1$, it contributes at least $(\Delta-a-s_i+1)_+$ to the
degree deficit.

Suppose $a<\delta_0$. Then $s_i\ge2$ for all $i$, so $b\le3q$
and $\Delta\le r+2q-1$. The degree sum gives $\Delta\ge6$ for $r=3$
and $\Delta\ge8$ for $r=4$. Hence $q=r-1$ and $b=\Delta$.
If $\delta_0-a+1\ge4$, there are at most $\lfloor (r-1)/2\rfloor$
components. Then $b\le2r-2+\lfloor (r-1)/2\rfloor<\Delta=b$, a contradiction.

\Needspace{8\baselineskip}
The degree sum gives $n\le9,13,15$ for $(r,\Delta)=(3,6),(4,8),(4,9)$,
respectively. Indeed, $2U_r(n)-n\Delta$ increases for $n\ge n_*(r)$
and is positive at $n=11,14,16$ in the three cases. For $(r,\Delta)=(3,6)$
we also have $2E-10\Delta=2>0$ at $n=10$. Checking
$2\le\delta_0-n+\Delta+1\le3$ leaves the four rows below.
In each, $s_i\ge3$ and there are at least $b-2r+2$ odd components.
Since $b=\Delta$, these facts force the listed orders.
\[
\begin{array}{c|rr|c|rr}
 r & n & \Delta &(s_i)&\text{Deficit in }B\text{ at least}&n\Delta-2E\\
 \hline
 3 & 8  & 6 &(3,3)   &12&6\\
 4 & 11 & 8 &(3,5)   &14&8\\
 4 & 13 & 8 &(3,5)   &3 &0\\
 4 & 15 & 9 &(3,3,3) &9 &3
\end{array}
\]
In each row the last two columns contradict~\eqref{eq:smallcheck}.

Now suppose $a\ge\delta_0$ and $2r+2\le n<n_*(r)$. In the order of
the six $(r,n)$ pairs above, the lower bounds $\lceil2E/n\rceil$
on $\Delta$ are $6,6,7,8,8,8$, and the upper bounds $n-\delta_0+r-1$
on $\Delta+q$ are $6,5,6,8,9,8$. This gives the tuples below, with
$b=\Delta-r+1+q$ and $a=n-b$.
Since $\Delta\ge a$ throughout, the last two columns
contradict~\eqref{eq:deficiency}.
\[
\begin{array}{c|rrr|rr}
 r & n & \Delta &q &(b-2q)(\Delta-a)-2q&n\Delta-2E\\
 \hline
 3 & 8 &6&0 &8&6\\
 4 &10 &8&0 &15&8\\
 4 &11 &8&0 &10&8\\
 4 &11 &9&0 &24&19\\
 4 &11 &8&1 &10&8\\
 4 &12 &8&0 &5&4
\end{array}
\]

We are left with $a\ge\delta_0$ and $n\ge n_*(r)$. Write $n=2N+\varepsilon$.
Here $b\le N+\varepsilon-1$ and $N+1=\delta_0\le\Delta\le5r-7+\varepsilon$.
These inequalities give $N+1<2f_r$ for $r=3,4$. The degree sum
$2E/n=N+(N\varepsilon+2f_r)/n$ then gives $\Delta\ge N+\varepsilon+1$. Since $\Delta=b+r-1-q$ and $b\le N+\varepsilon-1$, we obtain $q\le r-3$.
If $q>0$, we must therefore have $r=4$, $q=1$, $a=N+1$, and
$\Delta=N+\varepsilon+1$. If $\varepsilon=0$, then $2E\le n\Delta$ gives $N\ge10$.
If $\varepsilon=1$, at least $b-3=N-3$ vertices are isolated in $G[B]$.
Each contributes at least one to the deficit since $\Delta-a=1$.
Thus $N-3\le n\Delta-2E=3N-18$ and $N\ge8$.

In these cases $b\ge8$ and $a=\delta_0\ge9$.
At least five vertices of $B$ are isolated in $G[B]$ and adjacent
to every vertex of $A$. Thus $p\le3$, and any two vertices of $A$
have at least four common neighbors in $B$, giving $\Delta(J)\le3$. We have
$m_y\le d_B(y)$ for $y\in B$. If $m_y=d_B(y)$, then
$m_y\ge p-3+d_B(y)$. If $m_y<d_B(y)$, each neighbor of $y$ in $B$
misses at most two vertices in $A$, so it shares at least
$a-d_B(y)-1\ge8-d_B(y)$ neighbors in $A$ with $y$.
Equation~\eqref{eq:localB} gives $m_y\ge p-3+d_B(y)$ here as well.
For any barrier of $J$, we have $t\le p\le3$. Lemma~\ref{lem:split}
then gives $10\le S\le2p+4-K$, forcing $p=3$ and $K=0$.
Consequently $M\ge2e_B$ and $e_A\le10$, so $S\ge10$ forces
$e_B=M=0$. The bound $\Delta(J)\le h=2$ gives $e_A\le f(3,2)=9$,
contrary to $S\ge10$.

Thus $q=0$, and $B$ is independent. If $p\le r-1$, then
\eqref{eq:edgecaps} forces $K=0$ and $S=f_r$. Since $K=0$ gives $a\le\lceil n/2\rceil\le\delta_0$,
$M=0$, and this gives the balanced construction.
Suppose $p\ge r$. Each vertex of $B$ misses a vertex of $A$, so
$M\ge b$. Since $B$ is independent, Lemma~\ref{lem:alpha} gives
$b\le4$ for $r=3$ and $b\le7$ for $r=4$. Also,
$2e(G)=2ab-2M+2e_A\le2ab+a(r-1)-b$. Completing the square gives
\[
 0\ge 2E-(2ab+a(r-1)-b)
 =\frac{(n-2b-r+1)^2}{2}+2f_r-\frac{(r-1)^2+\varepsilon}{2}-(r-2)b .
\]
For $r=3$, the terms after the square sum to
$10-\varepsilon/2-b\ge11/2>0$. For $r=4$, they sum to
$(31-\varepsilon)/2-2b\ge1>0$. Both cases give a contradiction.
This completes the proof of Theorem~\ref{thm:main}.

\section*{Funding}
This work was supported by the National Natural Science Foundation of
China (Grant No.\ 12171088).

\section*{Declaration of generative AI and AI-assisted technologies}

ChatGPT (OpenAI) was used to assist the research reported in this article.

\Needspace{10\baselineskip}

\end{document}